\pdfoutput=1
\documentclass[review,12pt,authoryear]{elsarticle}
\usepackage[margin=1in]{geometry}
\usepackage{amsmath,amssymb,amsthm}
\usepackage{graphicx,subcaption,color}
\journal{Statistics \& Probability Letters}

\newtheorem{theorem}{Theorem}
\newtheorem{proposition}{Proposition}
\newtheorem{corollary}{Corollary}
\newtheorem{assumption}{Assumption}

\newcommand{\bbR}{\mathbb R}
\newcommand{\bbP}{\mathbb P}
\newcommand{\sK}{\mathcal K}
\newcommand{\sE}{\mathcal E}
\newcommand{\sX}{\mathcal X}
\newcommand{\intr}{\operatorname{int}}
\newcommand{\cl}{\operatorname{cl}}
\newcommand{\conv}{\operatorname{conv}}
\newcommand{\ext}{\operatorname{ext}}
\newcommand{\dist}{\operatorname{dist}}

\begin{document}
\begin{frontmatter}
\title{A Large Deviations Principle for Sample Clouds}
\author{Harsha Honnappa\corref{cor}}
\ead{honnappa@purdue.edu}
\cortext[cor]{Corresponding author}
\affiliation{organization={Edwardson School of Industrial Engineering, Purdue University},
  city={West Lafayette}, state={IN}, country={USA}}

\begin{abstract}
Let $X_1,X_2,\ldots$ be i.i.d.\ random vectors in $\bbR^d$, and let $b_n>0$ be constants such that $X_1/b_n$ satisfies a large
deviations principle with speed $\log n$ and good rate function $q$. We prove that the random sets $\{X_1/b_n,\ldots,X_n/b_n\}$
satisfy a large deviations principle with the same speed in the Hausdorff metric. The rate function is infinite at the compact
sets that do not contain the limit set $\{q\le1\}$. At every other compact set it is the sum of $q(y)-1$ over the points $y$ of
this set outside the limit set. We derive large deviations principles for the convex hull and for the componentwise maximum of the scaled
samples, and we describe the shape of the sample conditionally on a rare event.
\end{abstract}

\begin{keyword}
large deviations \sep sample cloud \sep limit set \sep Hausdorff metric \sep convex hull \sep multivariate extremes
\MSC[2020] 60F10 \sep 60D05 \sep 60G70
\end{keyword}
\end{frontmatter}

\section{Introduction}\label{sec:intro}
Let $X_1,X_2,\ldots$ be i.i.d.\ random vectors in $\bbR^d$, and let $(b_n)_{n\ge2}$ be a sequence of positive numbers. Following
\citet{BaNo2020}, we call the random set $\sX_n:=\{X_i/b_n:i\le n\}$ the \emph{sample cloud}. Suppose that $X_1$ has tails that decay regularly and faster than every power; for instance that $d=1$, $X_1\ge0$ and $-\log\bbP(X_1>x)$ is regularly
varying in $x$ with a positive index. Then there exist constants $b_n$ such that the sample clouds converge in the Hausdorff metric to a deterministic compact set, which is called the
\emph{limit set} \citep{DaMuRe1988,KiRe1991}.

Limit sets are used in the statistics of multivariate extremes, because their shape describes the dependence between the extremes of the
components of $X_1$. 
For instance, \citet[Section~3]{NoWa2022} relate the shape to the conditional extreme value model. \citet{SiTa2024} estimate the limit set for $d=2$, and \citet{WaCa2024} fit a
parametric model for its shape to estimate the probabilities of joint extreme events. A large deviations principle for the sample clouds
gives, in addition, the probability that the shape of a large sample differs from the limit set and the most likely shape in that case.

In this paper we prove such a principle. Suppose that $X_1/b_n$ satisfies a large deviations principle with speed $\log n$ and a lower
semicontinuous rate function $q$, and let $\sE:=\{y:q(y)\le1\}$. Under standard regularity conditions on $q$, stated in Assumption~\ref{ass:ldp},
Theorem~\ref{thm:cloud} shows that the sample clouds satisfy a weak large deviations principle in the Hausdorff metric with speed $\log n$, with rate function $I(K)=\sum_{y\in K\setminus\sE}(q(y)-1)$ if $\sE\subseteq K$, and $I(K)=+\infty$ otherwise, on the nonempty compact subsets $K$ of $\bbR^d$. Here, each point of $K$ outside $\sE$ stands for an outlying sample.
Furthermore, if $q$ is a good rate function, then the large deviations principle is full, with $I$ correspondingly a good rate function. In that case, the sample clouds converge in probability to $\sE$, so that $\sE$ is the limit set.

Theorem~\ref{thm:cloud} also covers regularly varying tails, in which case $q$ is not a good rate function. If $d=1$, $b_n=n$, and both tails of $X_1$ are regularly
varying with index $-\alpha$, where $\alpha>1$, then $q(0)=0$ and $q(y)=\alpha$ for $y\ne0$, so that every point of $K$ outside the origin
costs $\alpha-1$. This cost per point is analogous to the cost per jump in the weak large deviations principle of \citet[Theorem~4.2]{RhBlZw2019} for heavy-tailed L\'evy
processes. In the terminology of \citet[Chapter~3]{NaWiZw2022}, the large sum $X_1+\cdots+X_n$ of heavy-tailed variables follows the `catastrophe' principle
and is caused by a few large summands, whereas a large sum of light-tailed variables follows the `conspiracy' principle and arises from many
moderately large summands. The sample cloud, in contrast, follows the catastrophe principle for light and heavy tails alike
(Figure~\ref{fig:deviation}).

The proof of Theorem~\ref{thm:cloud} is elementary. In the upper bound, a union bound over the at most $n^k$ choices of the samples near
$k$ given points outside $\sE$ produces the term $-1$ for each point, and in the lower bound the sample is split into $k$ groups, so that
the events for different points are independent.

In Section~\ref{sec:conseq} we derive large deviations principles for the convex hulls and for the componentwise maxima of the sample
clouds from Theorem~\ref{thm:cloud} by the contraction principle, and we prove a conditional limit theorem for the shape of the sample
cloud given a rare event. For the componentwise maximum of Gaussian samples, large deviations are studied by \citet{vdHHo2019} for $d=2$
and by \citet{HoPaJa2018} for general $d$. In particular, \citet{vdHHo2019} determine whether one sample or two samples attain the maxima
of the two components, given that both maxima are unusually large, and the conditional limit theorem gives, in addition, the positions of
the samples that attain these maxima. The results of Section~\ref{sec:conseq} hold whenever $X_1/b_n$ satisfies a large deviations
principle with speed $\log n$ and a good rate function, and therefore extend beyond the Gaussian setting.

\section{The Large Deviations Principle}\label{sec:ldp}
Let $\|\cdot\|$ be a norm on $\bbR^d$, for instance the Euclidean norm or the maximum norm
$\|y\|=\max_{j\le d}|y_j|$. We
write $\intr G$ and $\cl G$ for the interior and the closure of
a subset $G$ of a metric space. Let $\inf\emptyset:=+\infty$ and $\log0:=-\infty$. A function on a metric space with values in
$[0,\infty]$ is called a \emph{rate function} if it is lower semicontinuous, and a \emph{good rate function} if, in addition, the sets on
which it is at most $s$ are compact for all $s\ge0$; see
\citet[Section~1.2]{DeZe2010}.

Let $\sK$ denote the family of nonempty compact subsets of $\bbR^d$. For $y\in\bbR^d$, $r>0$ and $K\in\sK$ let
$B_r(y):=\{z:\|z-y\|\le r\}$, $\dist(y,K):=\min_{z\in K}\|y-z\|$ and $U_r(K):=\{z:\dist(z,K)<r\}$. The Hausdorff metric on $\sK$ is
\[
 d_H(K,K'):=\max\Bigl\{\max_{y\in K}\dist(y,K'),\ \max_{y\in K'}\dist(y,K)\Bigr\},\qquad K,K'\in\sK .
\]
For every $R>0$ the set $\sK_R:=\{K\in\sK:K\subseteq B_R(0)\}$ is compact in $(\sK,d_H)$; see \citet[Section~1.8]{Sc2014}. The map
$(x^1,\ldots,x^n)\mapsto\{x^1,\ldots,x^n\}$ from $(\bbR^d)^n$ to $\sK$ is continuous, so that $\sX_n$ is a random element of $\sK$.

Theorem~\ref{thm:cloud} below is stated under the following assumption.

\begin{assumption}\label{ass:ldp}
The sequence $(X_1/b_n)$ satisfies a \emph{large deviations principle} in $\bbR^d$ with speed $\log n$ and a rate function
$q:\bbR^d\to[0,\infty]$; that is, for every Borel set $G\subseteq\bbR^d$,
\begin{equation}\label{eq:one}
 -\inf_{\intr G}q\ \le\ \liminf_{n\to\infty}\frac{\log\bbP(X_1\in b_nG)}{\log n}
 \ \le\ \limsup_{n\to\infty}\frac{\log\bbP(X_1\in b_nG)}{\log n}\ \le\ -\inf_{\cl G}q .
\end{equation}
Moreover, the set $\sE:=\{y:q(y)\le1\}$ is compact, the set $\{y:q(y)<1\}$ is dense in $\sE$, and
$\inf\{q(y):\dist(y,\sE)\ge\delta\}>1$ for every $\delta>0$.
\end{assumption}

The set $\sE$ is not empty, because~\eqref{eq:one} with $G=\bbR^d$ gives $\inf q=0$, so that $q(y)<1$ for some $y$.

For a set $A$ and a function $f:A\to[0,\infty]$, let $\mathcal F(A)$ be the family of finite subsets of $A$, including $\emptyset$, and let
\[
 S_F:=\sum_{y\in F}f(y),\qquad F\in\mathcal F(A),\qquad S_\emptyset:=0 .
\]
The family $\mathcal F(A)$ is directed, since $F\cup F'\in\mathcal F(A)$ for all $F,F'\in\mathcal F(A)$, and since $f\ge0$,
\[
 S_F\le S_{F'}\qquad\text{for all }F,F'\in\mathcal F(A)\text{ with }F\subseteq F'.
\]
We define
\[
 \sum_{y\in A}f(y):=\sup_{F\in\mathcal F(A)}S_F=:s\ \in[0,\infty].
\]
The supremum $s$ is the limit of the net $(S_F)_{F\in\mathcal F(A)}$, that is, for every $t<s$ there exists $F_0\in\mathcal F(A)$ such that
$S_F>t$ for every $F\in\mathcal F(A)$ that contains $F_0$. If $A$ is finite, then $\sum_{y\in A}f(y)=S_A$. If $A=\{y_1,y_2,\ldots\}$ with
distinct points $y_k$, then
\[
 \sum_{y\in A}f(y)=\lim_{N\to\infty}\sum_{k=1}^Nf(y_k),
\]
because every $F\in\mathcal F(A)$ is contained in $\{y_1,\ldots,y_N\}$ for some $N$. If the set $A_+:=\{y\in A:f(y)>0\}$ is uncountable, then
\begin{equation}\label{eq:uncount}
 \sum_{y\in A}f(y)=+\infty .
\end{equation}
Indeed, $A_+=\bigcup_{m\ge1}A_m$ with $A_m:=\{y\in A:f(y)>1/m\}$, so that some $A_m$ is infinite, and $S_F\ge\#F/m$ for every finite
$F\subseteq A_m$, where $\#F$ denotes the number of elements of $F$.

For $K\in\sK$ let
\begin{equation}\label{eq:I}
 I(K):=\begin{cases}\displaystyle\sum_{y\in K\setminus\sE}\bigl(q(y)-1\bigr), & \sE\subseteq K,\\[1ex]
 +\infty, & \sE\not\subseteq K.\end{cases}
\end{equation}
Since $q>1$ outside $\sE$, \eqref{eq:uncount} shows that $K\setminus\sE$ is at most countable if $I(K)<\infty$. Moreover, let $\sE\subseteq K$ and
$\delta>0$, and let $D_\delta:=\{y\in K:\dist(y,\sE)\ge\delta\}$. This set is compact and disjoint from $\sE$, and if it is not empty, then
$c_\delta:=\min_{y\in D_\delta}q(y)>1$, because $q$ is lower semicontinuous. Hence
\[
 I(K)\ \ge\ \sum_{y\in D_\delta}\bigl(q(y)-1\bigr)\ \ge\ \sum_{y\in D_\delta}(c_\delta-1)\ =\ (c_\delta-1)\,\#D_\delta ,
\]
so that $\#D_\delta\le I(K)/(c_\delta-1)$.
A set that adds a continuum to $\sE$ therefore has an infinite rate, whereas the points of $K$ outside $\sE$ may form a sequence that
accumulates at the boundary of $\sE$.

For a Borel set $\mathfrak G\subseteq\sK$ we consider the bounds
\begin{equation}\label{eq:bounds}
 -\inf_{\intr\mathfrak G}I\ \le\ \liminf_{n\to\infty}\frac{\log\bbP(\sX_n\in\mathfrak G)}{\log n}
 \ \le\ \limsup_{n\to\infty}\frac{\log\bbP(\sX_n\in\mathfrak G)}{\log n}\ \le\ -\inf_{\cl\mathfrak G}I .
\end{equation}

\begin{theorem}\label{thm:cloud}
(i) Under Assumption~\ref{ass:ldp}, the function $I$ is a rate function on $(\sK,d_H)$ with $I(K)=0$ if and only if $K=\sE$, the lower
bound in~\eqref{eq:bounds} holds for every Borel set $\mathfrak G\subseteq\sK$, and the upper bound holds for every Borel set
$\mathfrak G\subseteq\sK$ with compact closure.
(ii) If~\eqref{eq:one} holds with a good rate function $q$, then $I$ is a good rate function, and both bounds in~\eqref{eq:bounds} hold for
every Borel set $\mathfrak G\subseteq\sK$.
\end{theorem}

Part (i) is a weak large deviations principle, and part (ii) is a full large deviations principle. If~\eqref{eq:one} holds with a good
rate function $q$, then the conditions in Assumption~\ref{ass:ldp} other than~\eqref{eq:one} hold, because $\sE$ is compact, the infimum of $q$ over the
closed set $\{y:\dist(y,\sE)\ge\delta\}$ is either $+\infty$ or attained, so that it is larger than $1$, and $\{q<1\}$ is dense in $\sE$ by
part (ii) of the following proposition, which is proved in Section~\ref{sec:proof}.

\begin{proposition}\label{prop:hom}
Suppose that~\eqref{eq:one} holds with a good rate function $q$. (i) If $q$ takes a value in $(0,\infty)$, then there exists $p\in(0,\infty)$ such that $q(ty)=t^pq(y)$ for all $t>0$ and $y\in\bbR^d$,
and $b_{\lfloor n^r\rfloor}/b_n\to r^{1/p}$ for every $r>0$.
(ii) The set $\{y:q(y)<1\}$ is dense in $\sE$.
\end{proposition}

Following Proposition~\ref{prop:hom}, eq. \eqref{eq:one} requires the tails of $X_1$ to
decay regularly, in the sense that $b_{\lfloor n^r\rfloor}/b_n\to r^{1/p}$ and $q(ty)=t^pq(y)$. In dimension one, let $X_1\ge0$ be
unbounded, let $b_n:=\inf\{x:\bbP(X_1>x)\le1/n\}$, and let $f$ be a decreasing function with $f(1/\log n)=b_n$.
\citet[Proposition~2.1]{Pr1996} shows that $X_1/f(\varepsilon)$ satisfies a large deviations principle as $\varepsilon\downarrow0$ with the
rate function $y^p$ on $[0,\infty)$ if and only if $-\log\bbP(X_1>x)$ is regularly varying in $x$ with index $p$. By contrast, if $\bbP(X_1=2^k)$ is proportional to $\exp(-4^k)$ for $k\ge1$, then $X_1$ has light tails, but~\eqref{eq:one}
does not hold for any constants $b_n$ and good rate function $q$ that takes a value in $(0,\infty)$. Indeed, such a function $q$ would be finite
on $(0,\infty)$ by Proposition~\ref{prop:hom}, so that for small $\eta>0$ each of the intervals $b_n(1-\eta,1+\eta)$ and
$b_n(\frac32-\eta,\frac32+\eta)$ would contain a power of $2$ for all large $n$, whereas the ratio of two powers of $2$ is never close
to $\frac32$.

\citet[Theorem~1(i) and Lemma~4.4]{Pr1996} shows that if $(b_n)$ increases to $+\infty$, $b_{\lfloor n^r\rfloor}/b_n\to r^{1/p}$ for some
$p\in(0,\infty)$ and every $r>0$, and the sample clouds converge in probability to a compact set $S\ne\{0\}$, then~\eqref{eq:one} holds
with the good rate function $q(y)=\inf\{r^p:r>0,\ y\in rS\}$, and $\sE=S$. Conversely, \citet[Theorem~1(iii)]{Pr1996} shows that the
sample clouds converge in probability to $\sE$ if $(b_n)$ increases to $+\infty$, if $b_n=f(1/\log n)$ for a decreasing function $f$ such
that $X_1/f(\varepsilon)$ satisfies a large deviations principle with a good rate function $q$ as $\varepsilon\downarrow0$, and if $q$ satisfies three further
conditions. In contrast, Theorem~\ref{thm:cloud}(ii) gives the convergence of the sample clouds in probability to $\sE$ whenever~\eqref{eq:one} holds with a good
rate function, because the infimum of $I$ over the closed set $\{K:d_H(K,\sE)\ge\delta\}$ is positive for every $\delta>0$.

\begin{figure}[t]\centering
\includegraphics{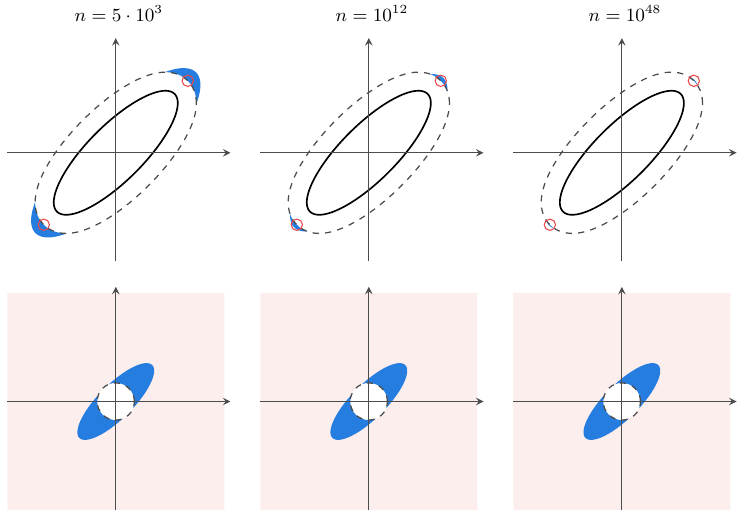}
\caption{The blue region in each panel is the region of smallest area that contains a sample in $A_\delta$ with conditional
probability $0.9$, given $\sX_n\in\mathfrak F_\delta$, for the Euclidean norm, $\delta=0.3$ and, from left to right, $n=5\cdot10^3$, $10^{12}$ and $10^{48}$.
The top row shows Gaussian samples with unit variances and correlation $\rho=0.8$, and $b_n=\sqrt{2\log n}$. The ellipse is the
boundary of $\sE$, the dashed curve is the boundary of $A_\delta$, and the circles are centred at $\pm y^*$. The bottom row shows
samples with the bivariate $t$ distribution with $\nu=3$ and the same matrix $\Sigma$, and $b_n=n$, so that $\sE=\{0\}$. The dashed
circle is the boundary of $A_\delta$, and the pale red region outside this circle is $A_\delta$. Every point $y$ of this region gives a
set $\{0,y\}$ that minimizes $I$ over $\mathfrak F_\delta$.}\label{fig:deviation}
\end{figure}

Figure~\ref{fig:deviation} illustrates Theorem~\ref{thm:cloud} for the event that the sample cloud leaves a neighbourhood of $\sE$.
For $\delta>0$ let $A_\delta:=\{y:\dist(y,\sE)\ge\delta\}$, and let $\mathfrak F_\delta$ be the closed set of all $K\in\sK$ that intersect
$A_\delta$. Every $K\in\mathfrak F_\delta$ with $I(K)<\infty$ contains $\sE$ and a point $y\in A_\delta$, so that $I(K)\ge q(y)-1$, with
equality if $K=\sE\cup\{y\}$. Let $X_1$ be Gaussian on $\bbR^2$ with mean zero and covariance matrix $\Sigma$ with unit variances and
correlation $\rho\in(0,1)$, let $b_n=\sqrt{2\log n}$, and let $\|\cdot\|$ be the Euclidean norm. By the G\"artner--Ellis theorem
\citep[Theorem~2.3.6]{DeZe2010}, \eqref{eq:one} holds with the good rate function $q(y)=\langle y,\Sigma^{-1}y\rangle$, and $\sE$ is an
elliptical disc whose longest semi-axis has the length $a:=\sqrt{1+\rho}$ and the direction of $(1,1)$. The minimum of $q$ over $A_\delta$
is $(1+\delta/a)^2$, and the minimizers of $q$ over $A_\delta$ are $y^*:=(a+\delta)(1,1)/\sqrt2$ and $-y^*$, so that $\sE\cup\{y^*\}$ and
$\sE\cup\{-y^*\}$ minimize $I$ over $\mathfrak F_\delta$. Since the sets $\sE\cup\{ty^*\}$ with $t>1$ lie in the interior of
$\mathfrak F_\delta$, Theorem~\ref{thm:cloud}(ii) gives
\[
 \lim_{n\to\infty}\frac{\log\bbP(\sX_n\in\mathfrak F_\delta)}{\log n}=1-(1+\delta/a)^2 .
\]
Given $\sX_n\in\mathfrak F_\delta$, a sample in $A_\delta$ has a conditional density on $A_\delta$ that is proportional to $n^{-q(y)}$,
because the density of $X_1/b_n$ is proportional to $\exp(-b_n^2q(y)/2)=n^{-q(y)}$. The regions in the top row of
Figure~\ref{fig:deviation} are therefore sublevel sets of $q$ in $A_\delta$, and these regions shrink to the points $\pm y^*$ as $n\to\infty$.

Observe that Theorem~\ref{thm:cloud}(i) also applies to samples with regularly varying tails, in which case $q$ is not a good rate function. Let $d=1$
and $b_n=n$, and let $\bbP(X_1>x)$ and $\bbP(X_1<-x)$ be regularly varying with indices $-\alpha$ and $-\beta$, where $\alpha,\beta>1$.
Since $\bbP(X_1\ge un)=n^{-\alpha+o(1)}$ and $\bbP(X_1\in n(u,v))=n^{-\alpha+o(1)}$ for $0<u<v$, and similarly for negative values,
Assumption~\ref{ass:ldp} holds with $q(0)=0$, $q(y)=\alpha$ for $y>0$ and $q(y)=\beta$ for $y<0$, so that
$\sE=\{0\}$. The rate function~\eqref{eq:I} is then
\[
 I(K)=(\alpha-1)\,k_+(K)+(\beta-1)\,k_-(K)\quad\text{if }0\in K,\qquad I(K)=+\infty\quad\text{if }0\notin K,
\]
where $k_+(K)$ and $k_-(K)$ are the numbers, possibly infinite, of positive and of negative points of $K$. This expression is analogous to the rate
function of \citet[Theorem~4.2]{RhBlZw2019}, in which each upward jump of a step function costs $\alpha-1$ and each downward jump costs $\beta-1$. \citet{HuSa2010} study the point
processes of such samples, with the times $i/n$ attached to the points $X_i/n$, and obtain exact asymptotics for the events that one
large sample causes.

For regularly varying tails, the rate function does not determine the position of the sample in $A_\delta$. In Figure~\ref{fig:deviation} $X_1$ has the bivariate $t$
distribution with $\nu>1$ degrees of freedom and the matrix $\Sigma$ above. Observe that the density is proportional to
$(1+\langle x,\Sigma^{-1}x\rangle/\nu)^{-(\nu+2)/2}$, and let $b_n=n$. Assumption~\ref{ass:ldp} holds with $q(y)=\nu$ for $y\ne0$ and $q(0)=0$, so that $\sE=\{0\}$.
Every set $\{0,y\}$ with $\|y\|\ge\delta$ therefore minimizes $I$ over $\mathfrak F_\delta$, with $I(\{0,y\})=\nu-1$. Given
$\sX_n\in\mathfrak F_\delta$, a sample in $A_\delta$ has a conditional density on $A_\delta$ that is proportional to
$(1+n^2\langle y,\Sigma^{-1}y\rangle/\nu)^{-(\nu+2)/2}$, and after normalization the conditional density converges to a density
proportional to $\langle y,\Sigma^{-1}y\rangle^{-(\nu+2)/2}$. Hence the regions in the bottom row of Figure~\ref{fig:deviation} converge to a fixed one. For $\nu=3$ and $\rho=0.8$, the limit density at
$(u,u)$ is $9^{5/2}=243$ times its value at $(u,-u)$, but a constant factor of this kind vanishes from $\log\bbP/\log n$ as
$n\to\infty$, so that the rate function does not distinguish the two points.

\section{Consequences}\label{sec:conseq}
Throughout this section, \eqref{eq:one} is assumed to hold with a good rate function $q$. Let $\Phi$ be a continuous map from $(\sK,d_H)$ to a metric space.
By Theorem~\ref{thm:cloud}(ii) and the contraction principle \citep[Theorem~4.2.1]{DeZe2010}, the random elements $\Phi(\sX_n)$ then
satisfy a large deviations principle with speed $\log n$ and the good rate function $z\mapsto\inf\{I(K):K\in\sK,\ \Phi(K)=z\}$. The corollaries in this section are proved in Section~\ref{sec:proof}.

Let $\conv K$ denote the convex hull of a set $K$, let $\sK_{\mathrm c}$ be the family of nonempty compact convex subsets of $\bbR^d$,
and let $\ext C$ be the set of the extreme points of $C\in\sK_{\mathrm c}$.

\begin{corollary}\label{cor:hull}
The convex hulls $\conv\sX_n$ satisfy a large deviations principle in $(\sK_{\mathrm c},d_H)$ with speed $\log n$ and good rate function
\[
 I_{\mathrm c}(C):=\begin{cases}\displaystyle\sum_{y\in\ext C\setminus\sE}\bigl(q(y)-1\bigr), & \sE\subseteq C,\\[1ex]
 +\infty, & \sE\not\subseteq C.\end{cases}
\]
\end{corollary}

For Gaussian samples and $b_n=\sqrt{2\log n}$, \citet{Da2011} shows that $\conv\sX_n\to\sE$ almost surely, and
Corollary~\ref{cor:hull} is the large deviations counterpart of this convergence. If $\conv\sX_n$ is close to a set $C\in\sK_{\mathrm c}$ with $\sE\subsetneq C$, then the sample cloud has points
close to the extreme points of $C$ outside $\sE$, and each such extreme point $y$ contributes $q(y)-1$ to the rate $I_{\mathrm c}(C)$.
The other points of $C$ do not contribute to the rate, because $C$ is the convex hull of its extreme points.

For the componentwise maxima of the sample clouds, let $[d]:=\{1,\ldots,d\}$, let $\bigvee K:=(\max_{y\in K}y_j)_{j\in[d]}$ for
$K\in\sK$, and let $\sigma:=\bigvee\sE$. Inequalities between vectors are componentwise, and $a^+:=\max\{a,0\}$ for $a\in(-\infty,\infty]$.
For $x\in\bbR^d$ and nonempty $J\subseteq[d]$ let
\[
 Q_J(x):=\min\{q(y):y\in\bbR^d,\ y\le x,\ y_j=x_j\text{ for all }j\in J\}\in[0,\infty].
\]

\begin{corollary}\label{cor:max}
The componentwise maxima $\bigvee\sX_n$ satisfy a large deviations principle in $\bbR^d$ with speed $\log n$ and good rate function
\[
 I_{\mathrm m}(x):=\begin{cases}\displaystyle\min_\pi\sum_{J\in\pi}\bigl(Q_J(x)-1\bigr)^+, & x\ge\sigma,\\[1ex]
 +\infty, & \text{otherwise},\end{cases}
\]
where $\pi$ ranges over the partitions of $[d]$ into nonempty blocks.
\end{corollary}

For Gaussian samples with $d=2$ and $b_n=\sqrt{2\log n}$, \citet[Theorem~2]{vdHHo2019} prove the limit of
$\log\bbP(\bigvee\sX_n>u)/\log n$ for $u>\sigma$ that Corollary~\ref{cor:max} gives. \citet[Theorem~1]{HoPaJa2018} state that
$\log\bbP(\bigvee\sX_n\in G)/\log n$ tends to $1-\min_Gq$ for Gaussian samples, $b_n=\sqrt{2\log n}$ and certain closed convex sets
$G\subset\bbR^d$ with $\min_Gq>2$.
However, $1-\min_Gq$ is the limit for the event that the sample cloud has a point in $G$, and the limit for the event
$\bigvee\sX_n\in G$ can be different, because different samples can attain the maxima of different components. For $d=1$,
\citet{GiMa2014} prove large deviations principles for the maxima of i.i.d.\ random variables under conditions on the distribution
function.

Theorem~\ref{thm:cloud}(ii) also implies the following conditional limit theorem for the sample clouds.

\begin{corollary}\label{cor:shape}
Let $\mathfrak F\subseteq\sK$ be a closed set with $\inf_{\intr\mathfrak F}I=\inf_{\mathfrak F}I<\infty$, and let $\mathfrak M$ be the set
of all $K\in\mathfrak F$ with $I(K)=\inf_{\mathfrak F}I$. Then $\mathfrak M$ is not empty, and
$\bbP(\sX_n\in\mathfrak U\mid\sX_n\in\mathfrak F)\to1$ for every open set $\mathfrak U\subseteq\sK$ with $\mathfrak M\subseteq\mathfrak U$.
\end{corollary}

\begin{figure}[t]\centering
\begin{subfigure}[b]{0.49\textwidth}\centering
\includegraphics[height=5.2cm]{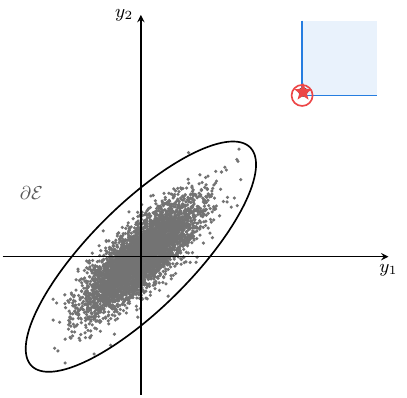}
\caption{$\rho=0.8$}\label{fig:cloud-a}
\end{subfigure}\hfill
\begin{subfigure}[b]{0.49\textwidth}\centering
\includegraphics[height=5.2cm]{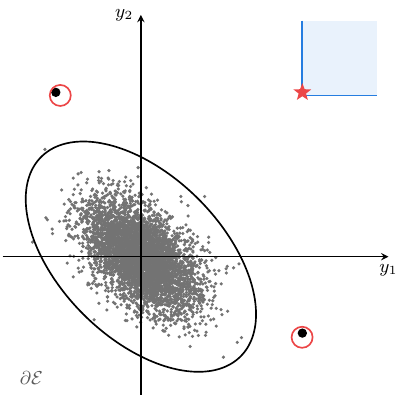}
\caption{$\rho=-0.5$}\label{fig:cloud-b}
\end{subfigure}
\caption{Two simulated sample clouds for $n=5000$ Gaussian samples with $d=2$, unit variances and correlation $\rho$, conditioned on
the event that $\bigvee\sX_n$ lies in the shaded region $\{x:x_1\ge c,\ x_2\ge c\}$ with $c=1.4$. The grey dots are the points
$X_i/b_n$, the black dots are the points that attain a maximum, the star is $\bigvee\sX_n$, and the ellipse is the boundary of $\sE$. The
circles are centred at the points outside $\sE$ of the set in $\mathfrak M$. In panel~(a) one sample attains both maxima, so that the star
covers this sample.}\label{fig:cloud}
\end{figure}

For instance, let $d=2$ and $b_n=\sqrt{2\log n}$, and let $X_1$ be Gaussian with mean zero, unit variances and correlation
$\rho\in(-1,1)$, so that $q(y)=(y_1^2-2\rho y_1y_2+y_2^2)/(1-\rho^2)$ and $\sigma=(1,1)$. Let $c>1$, and let $\mathfrak F$ be the set of
all $K\in\sK$ with $\bigvee K\ge(c,c)$. Let $K\in\mathfrak F$ contain $\sE$. If some $y\in K$ satisfies $y\ge(c,c)$, then
$I(K)\ge\min\{q(y):y\ge(c,c)\}-1=2c^2/(1+\rho)-1$, with equality if and only if $K=K^1:=\sE\cup\{(c,c)\}$. Otherwise $K$ contains two distinct points $y$ and $z$ with $y_1\ge c$ and $z_2\ge c$, and $I(K)\ge2c^2-2$, with equality if and only if
$K=K^2:=\sE\cup\{(c,\rho c),(\rho c,c)\}$. The sets obtained by multiplying the points of $K^1$ and $K^2$ outside $\sE$ by a number
$t>1$ lie in $\intr\mathfrak F$, and their rates converge to $I(K^1)$ and $I(K^2)$ as $t\downarrow1$, so that $\mathfrak F$ satisfies the
condition of Corollary~\ref{cor:shape}. Therefore $\mathfrak M=\{K^1\}$ if $2\rho c^2>1+\rho$, and $\mathfrak M=\{K^2\}$ if
$2\rho c^2<1+\rho$. \citet[Theorem~2]{vdHHo2019} show that, with conditional probability tending to one, one sample attains both
maxima in the first case and two samples attain them in the second case. Corollary~\ref{cor:shape} also gives the positions of these
samples, and Figure~\ref{fig:cloud} shows a simulated sample cloud for each case.

\section{Proofs}\label{sec:proof}
\begin{proof}[Proof of Proposition~\ref{prop:hom}]
The proof estimates $\bbP(X_1\in b_{\lfloor n^r\rfloor}B)$ for small balls $B$ by~\eqref{eq:one} at the index $\lfloor n^r\rfloor$ and at the index $n$. The argument is an analogue, for rate functions,
of the convergence of types theorem, which identifies the normalizing constants of a sequence of random variables with a nondegenerate
limit up to asymptotic equivalence. In a similar way, \citet[Lemma~4.3]{Pr1996} compares the sample sizes $n$ and $\lfloor rn\rfloor$ to
show that the constants $b_n$ of sample clouds that converge in probability satisfy $b_{\lfloor rn\rfloor}/b_n\to1$.

If $q$ takes no value in $(0,\infty)$, then (ii) holds because $\sE=\{q=0\}=\{q<1\}$. Suppose that $q(w)\in(0,\infty)$ for some $w\in\bbR^d$. For $r>0$ let
$m=m(n):=\lfloor n^r\rfloor$, so that $\log m/\log n\to r$, and let $c\in[0,\infty]$ be a limit point of the sequence $(b_m/b_n)$.

We first show that $c\in(0,\infty)$. There is a $z\ne0$ with $q(z)<\infty$, namely $z=w$ if $w\ne0$, and otherwise a point at which $q$
attains its infimum zero. Let $B$ be an open ball with centre $z$ whose closure does not contain the origin. If $b_m/b_n\to\infty$ along
a subsequence, then for every $R>0$ the set $b_mB$ is contained in $\{y:\|y\|\ge b_nR\}$ for all large $n$ of this subsequence,
and~\eqref{eq:one} gives
\[
 n^{-r\,q(z)+o(1)}\le\bbP(X_1\in b_mB)\le\bbP(\|X_1\|\ge b_nR)\le n^{-\inf\{q(y):\|y\|\ge R\}+o(1)} .
\]
This is a contradiction, because the infimum tends to $\infty$ as $R\to\infty$. The case $c=0$ is excluded in the same way with $m$ and
$n$ exchanged. Next we prove that
\begin{equation}\label{eq:scale}
 q(cy)=r\,q(y)\qquad\text{for all }y\in\bbR^d .
\end{equation}
Let $\varepsilon>0$. Along a subsequence with $b_m/b_n\to c$, the set $b_m\intr B_\varepsilon(y)$ is contained in
$b_nB_{2c\varepsilon}(cy)$ for all large $n$, so that~\eqref{eq:one} gives $\min_{B_{2c\varepsilon}(cy)}q\le r\,q(y)$. Since $q$ is lower
semicontinuous, $\varepsilon\downarrow0$ gives $q(cy)\le r\,q(y)$. The reverse inequality follows with $m$ and $n$ exchanged.

For $y=0$, \eqref{eq:scale} gives $q(0)=r\,q(0)$ for all $r>0$, so that $q(0)\in\{0,\infty\}$ and $w\ne0$. If a number $\lambda>0$ satisfies
$q(\lambda y)=q(y)$ for all $y\in\bbR^d$, then $q(\lambda^kw)=q(w)$ for all integers $k$, and $\lambda=1$ because the level sets of $q$ are
bounded. By~\eqref{eq:scale}, the limit point $c$ is therefore unique for every $r>0$, and if we denote it by $c(r)$, then $b_m/b_n\to c(r)$, and $c(rs)=c(r)\,c(s)$ for all $r,s>0$, because $q(c(r)c(s)y)=rs\,q(y)=q(c(rs)y)$ by~\eqref{eq:scale}. Let $r>1$. The case $c(r)=1$ contradicts~\eqref{eq:scale} for $y=w$. If $c(r)<1$, then the points
$c(r)^{-k}w$, $k\ge1$, are unbounded, although $q(c(r)^{-k}w)=r^{-k}q(w)\le q(w)$ by~\eqref{eq:scale}, which is a contradiction. Hence
$c(r)>1$ for $r>1$. The function $c$ is therefore increasing and multiplicative, so that $c(r)=r^{1/p}$ for some $p\in(0,\infty)$,
and~\eqref{eq:scale} gives $q(ty)=t^pq(y)$ for all $t>0$ and $y\in\bbR^d$, which proves (i). If $q(y)=1$, then $q(ty)=t^p<1$ for $t\in(0,1)$, and
$ty\to y$ as $t\uparrow1$, which proves (ii).
\end{proof}

In the proof of Theorem~\ref{thm:cloud}, part (i) rests on the local bounds~\eqref{eq:ub}
and~\eqref{eq:lb} below, which use Assumption~\ref{ass:ldp}. In part (ii), the conditions in Assumption~\ref{ass:ldp} other than~\eqref{eq:one} hold, as shown in
Section~\ref{sec:ldp}, and the proof adds the compactness of the level sets of $I$ and the exponential tightness~\eqref{eq:tight}, which use the assumption that $q$ is a good rate function.

\begin{proof}
\emph{The rate function.} Since $q>1$ outside $\sE$, we have $I\ge0$, and $I(K)=0$ if and only if $K=\sE$. Let $L\ge0$. We first show
that the level set $\{I\le L\}$ is closed, so that $I$ is a rate function. Let $K_m\to K$ in $\sK$ with $I(K_m)\le L$ for all $m$. Since
$\sE\subseteq K_m$ for all $m$ and $K$ is closed, we have $\sE\subseteq K$. Let $y^1,\ldots,y^k$ be distinct points of
$K\setminus\sE$, and let $r>0$ be such that the balls $B_r(y^l)$, $l\le k$, are pairwise disjoint and disjoint from $\sE$. If
$d_H(K_m,K)\le r$, then each ball $B_r(y^l)$ contains a point $z^l$ of $K_m$. The points $z^1,\ldots,z^k$ are distinct and lie
outside $\sE$, and therefore
\[
 L\ge I(K_m)\ge\sum_{l=1}^k\bigl(q(z^l)-1\bigr)\ge\sum_{l=1}^k\Bigl(\min_{B_r(y^l)}q-1\Bigr).
\]
As $r\downarrow0$, the minimum of $q$ over $B_r(y^l)$ converges to $q(y^l)$, because $q$ is lower semicontinuous. The supremum over
the finite subsets of $K\setminus\sE$ gives $I(K)\le L$. If $q$ is a good rate function, then every $K$ with $I(K)\le L$ is contained in the
compact set $\{q\le1+L\}$, so that the closed set $\{I\le L\}$ lies in $\sK_R$ for some $R>0$ and is compact.

\emph{Exponential tightness.} Suppose that $q$ is a good rate function. If $\sX_n\notin\sK_R$, then $\|X_i\|>b_nR$ for some $i\le n$. A union bound and~\eqref{eq:one} give
\begin{equation}\label{eq:tight}
 \limsup_{n\to\infty}\frac{1}{\log n}\log\bbP(\sX_n\notin\sK_R)\le1-\inf\{q(y):\|y\|\ge R\},
\end{equation}
and the right-hand side tends to $-\infty$ as $R\to\infty$, because the level sets of $q$ are bounded.

\emph{Local upper bound.} Under Assumption~\ref{ass:ldp}, we show that for every $K\in\sK$,
\begin{equation}\label{eq:ub}
 \lim_{\delta\downarrow0}\limsup_{n\to\infty}\frac{1}{\log n}\log\bbP\bigl(d_H(\sX_n,K)\le\delta\bigr)\le-I(K).
\end{equation}
Suppose first that $\sE\not\subseteq K$. Since $\{q<1\}$ is dense in $\sE$ by Assumption~\ref{ass:ldp} and $K$ is closed, there are a point
$y^0$ with
$q(y^0)<1$ and a radius $r>0$ such that the ball $B_{2r}(y^0)$ is disjoint from $K$. Let $\delta<r$. On the event
$\{d_H(\sX_n,K)\le\delta\}$ no point of $\sX_n$ lies in $B_r(y^0)$, and the lower bound in~\eqref{eq:one} gives
\[
 \bbP\bigl(d_H(\sX_n,K)\le\delta\bigr)\le\bigl(1-\bbP(\|X_1/b_n-y^0\|\le r)\bigr)^n
 \le\exp\bigl(-n^{1-q(y^0)+o(1)}\bigr),
\]
so that~\eqref{eq:ub} holds. Suppose now that $\sE\subseteq K$. Let $y^1,\ldots,y^k$ be distinct points of $K\setminus\sE$, let
$r>0$ be such that the balls $B_r(y^l)$, $l\le k$, are pairwise disjoint, and let $\delta\le r$. On the event
$\{d_H(\sX_n,K)\le\delta\}$ each ball $B_\delta(y^l)$ contains a point $X_{i_l}/b_n$ of the sample cloud, and the indices
$i_1,\ldots,i_k$ are distinct because the balls are disjoint. There are at most $n^k$ choices of these indices, so that the
probability of this event is at most $n^k\prod_{l=1}^k\bbP(X_1\in b_nB_\delta(y^l))$, and~\eqref{eq:one} yields
\[
 \limsup_{n\to\infty}\frac{1}{\log n}\log\bbP\bigl(d_H(\sX_n,K)\le\delta\bigr)\le-\sum_{l=1}^k\Bigl(\min_{B_\delta(y^l)}q-1\Bigr).
\]
Letting $\delta\downarrow0$ and taking the supremum over the finite subsets of $K\setminus\sE$, we obtain~\eqref{eq:ub}.

\emph{Local lower bound.} Under Assumption~\ref{ass:ldp}, we show that for every $K\in\sK$ with $I(K)<\infty$ and every $\delta>0$,
\begin{equation}\label{eq:lb}
 \liminf_{n\to\infty}\frac{1}{\log n}\log\bbP\bigl(d_H(\sX_n,K)<\delta\bigr)\ge-I(K).
\end{equation}
The set $K\setminus U_{\delta/2}(\sE)$ is compact and disjoint from $\sE$, so that $q-1$ is bounded below by a positive constant on
this set. Since $I(K)<\infty$, the set is finite. Let $y^1,\ldots,y^k$ be its elements, where $k\ge0$, and let $t\in(0,\delta)$. Since
$\{q<1\}$ is dense in the compact set $\sE$, there are points $\zeta^1,\ldots,\zeta^\nu$ with $q(\zeta^\alpha)<1$ such that the balls
$B_{\delta/4}(\zeta^\alpha)$, $\alpha\le\nu$, cover $\sE$. Let $W:=U_\delta(\sE)\cup\bigcup_{l=1}^kB_t(y^l)$. If $k\ge1$, divide
$\{1,\ldots,n\}$ into disjoint sets $N_1,\ldots,N_k$, each with at least $\lfloor n/k\rfloor$ elements. Let $\Omega_n'$ be the event
that each ball $B_{\delta/4}(\zeta^\alpha)$ contains a point of $\sX_n$, and let $\Omega_n''$ be the event that $\sX_n\subseteq W$ and
that for each $l\le k$ there is an $i\in N_l$ with $X_i/b_n\in B_t(y^l)$.

On $\Omega_n'\cap\Omega_n''$ we have $d_H(\sX_n,K)<\delta$. Indeed, every point of $W$ has distance less than $\delta$ from $K$, because
$\sE\subseteq K$, $y^l\in K$ and $t<\delta$. Conversely, let $y\in K$. If $y\in U_{\delta/2}(\sE)$, then $\|y-z\|<\delta/2$ for some
$z\in\sE$. The point $z$ lies in one of the balls $B_{\delta/4}(\zeta^\alpha)$, and this ball contains a point of $\sX_n$, whose distance
from $y$ is less than $\delta$. Otherwise $y=y^l$ for some $l$, and the ball $B_t(y^l)$ contains a point of $\sX_n$.

By the lower bound in~\eqref{eq:one}, the probability of $(\Omega_n')^c$ is at most
$\sum_{\alpha\le\nu}\exp(-n^{1-q(\zeta^\alpha)+o(1)})$, so that $\frac{1}{\log n}\log\bbP((\Omega_n')^c)\to-\infty$. Let $\kappa_n:=\bbP(X_1\in b_nW)$ and $p_l:=\bbP(X_1\in b_nB_t(y^l))$. Since
$B_t(y^l)\subseteq W$ and the samples are independent, for $k\ge1$
\begin{align*}
 \bbP(\Omega_n'')&=\prod_{l=1}^k\Bigl(\kappa_n^{|N_l|}-(\kappa_n-p_l)^{|N_l|}\Bigr)
 =\kappa_n^n\prod_{l=1}^k\Bigl(1-(1-p_l/\kappa_n)^{|N_l|}\Bigr)\\
 &\ge\kappa_n^n\prod_{l=1}^k\Bigl(1-\exp\bigl(-\lfloor n/k\rfloor p_l\bigr)\Bigr)
 \ge\kappa_n^n\prod_{l=1}^k\tfrac12\min\{1,\lfloor n/k\rfloor p_l\},
\end{align*}
because $1-\exp(-a)\ge\frac12\min\{1,a\}$ for $a\ge0$, and $\bbP(\Omega_n'')=\kappa_n^n$ for $k=0$. The set
$H:=\{y:\dist(y,\sE)\ge\delta\}$ is closed and disjoint from $\sE$, so that $h:=\inf_Hq>1$ by Assumption~\ref{ass:ldp}. Since $1-\kappa_n\le\bbP(X_1\in b_nH)=O(n^{-h'})$ for every $h'<h$ by~\eqref{eq:one}, we have $n(1-\kappa_n)\to0$ and hence
$\kappa_n^n\to1$. Furthermore, \eqref{eq:one} gives $\liminf_n\frac{1}{\log n}\log(\lfloor n/k\rfloor p_l)\ge1-q(y^l)$, and $1-q(y^l)<0$.
Since $\bbP(d_H(\sX_n,K)<\delta)\ge\bbP(\Omega_n'')-\bbP((\Omega_n')^c)$, the left-hand side of~\eqref{eq:lb} is at least
$-\sum_{l=1}^k(q(y^l)-1)\ge-I(K)$.

\emph{Conclusion.} The lower bound in~\eqref{eq:bounds} follows from~\eqref{eq:lb}, because for every $K\in\intr\mathfrak G$ there is a
$\delta>0$ with $\{K':d_H(K',K)<\delta\}\subseteq\mathfrak G$. For the upper bound let $\mathfrak F:=\cl\mathfrak G$ and let
$L<\inf_{\mathfrak F}I$ be finite. If $\mathfrak F$ is compact, then by~\eqref{eq:ub} every $K\in\mathfrak F$ has a $\delta_K>0$ with
$\limsup_n\frac{1}{\log n}\log\bbP(d_H(\sX_n,K)\le\delta_K)\le-L$, and finitely many of the open balls $\{K':d_H(K',K)<\delta_K\}$ cover
$\mathfrak F$, so that $\limsup_n\frac{1}{\log n}\log\bbP(\sX_n\in\mathfrak F)\le-L$. This proves part (i). If $q$ is a good rate function, then~\eqref{eq:tight} gives an $R$ with $\limsup_n\frac1{\log n}\log\bbP(\sX_n\notin\sK_R)\le-L$, and the compact set
$\mathfrak F\cap\sK_R$ satisfies the bound just proved, so that $\limsup_n\frac{1}{\log n}\log\bbP(\sX_n\in\mathfrak F)\le-L$ for every closed
set $\mathfrak F$. Letting $L\uparrow\inf_{\mathfrak F}I$ proves part (ii).
\end{proof}

\begin{proof}[Proof of Corollary~\ref{cor:hull}]
The set $\conv K$ is compact for $K\in\sK$, and the map $K\mapsto\conv K$ is continuous, because
$d_H(\conv K,\conv K')\le d_H(K,K')$. By the first paragraph of Section~\ref{sec:conseq}, it remains to compute the infimum of $I(K)$ over all $K\in\sK$ with $\conv K=C$. If
$\conv K=C$ and $I(K)<\infty$, then $\sE\subseteq K\subseteq C$. Since $K$ contains every extreme point of $\conv K$, we have
$I(K)\ge I_{\mathrm c}(C)$. Conversely, let $I_{\mathrm c}(C)<\infty$ and $K:=\sE\cup\ext C$. This set is compact. Indeed, if a sequence
of distinct points $y^m\in\ext C\setminus\sE$ converges to $y$, then $q(y^m)\to1$ because $I_{\mathrm c}(C)<\infty$, and $q(y)\le1$
because $q$ is lower semicontinuous. Since $\sE\subseteq C$ and $C$ is the convex hull of its extreme points, we have $\conv K=C$,
and $I(K)=I_{\mathrm c}(C)$.
\end{proof}

\begin{proof}[Proof of Corollary~\ref{cor:max}]
Since all norms on $\bbR^d$ are equivalent, there is a constant $C$ with $|y_j|\le C\|y\|$ for all $y\in\bbR^d$ and $j\in[d]$. Every component of $\bigvee K-\bigvee K'$ therefore has absolute value at most $C\,d_H(K,K')$, so that the map $K\mapsto\bigvee K$ is continuous. Let $\bigvee K=x$ and
$I(K)<\infty$. Then $\sE\subseteq K$, and therefore $x\ge\sigma$. For each $j\in[d]$ choose a point of $K$ whose $j$th component is equal
to $x_j$. The sets of indices for which the same point was chosen form a partition $\pi$ of $[d]$, and the point $z^J$ that was chosen
for the indices in $J\in\pi$ satisfies $q(z^J)\ge Q_J(x)$. The points $z^J$ are distinct, and $(Q_J(x)-1)^+=0$ if $z^J\in\sE$, so that
$I(K)\ge\sum_{J\in\pi}(Q_J(x)-1)^+\ge I_{\mathrm m}(x)$. Conversely, let $I_{\mathrm m}(x)<\infty$, let $\pi$ attain the minimum, and for
$J\in\pi$ let $y^J$ be a point at which the minimum $Q_J(x)$ is attained. The set $K:=\sE\cup\{y^J:J\in\pi\}$ satisfies $\bigvee K=x$ and
$I(K)\le\sum_{J\in\pi}(q(y^J)-1)^+=I_{\mathrm m}(x)$.
\end{proof}

\begin{proof}[Proof of Corollary~\ref{cor:shape}]
A good rate function attains its infimum over every nonempty closed set. Therefore $\mathfrak M$ is not empty, and
$\beta:=\inf_{\mathfrak F\setminus\mathfrak U}I$ is larger than $\beta^*:=\inf_{\mathfrak F}I$. By Theorem~\ref{thm:cloud}(ii), $\bbP(\sX_n\in\mathfrak F)\ge n^{-\beta^*-\varepsilon}$ and
$\bbP(\sX_n\in\mathfrak F\setminus\mathfrak U)\le n^{-\beta^*-2\varepsilon}$ for some $\varepsilon>0$ and all large $n$.
\end{proof}
\section{Conclusion}\label{sec:concl}
We have proved a large deviations principle with speed $\log n$ for the sample clouds $\sX_n$ in the Hausdorff metric. Its rate function
$I(K)$ is the sum of $q(y)-1$ over the points $y$ of $K$ outside $\sE=\{q\le1\}$, and each such point stands for one outlying sample.
If $K$ does not contain $\sE$, then $I(K)$ is infinite. The principle is weak under Assumption~\ref{ass:ldp}, which also covers regularly varying tails, and it is full if $q$ is a good rate function. Proposition~\ref{prop:hom} shows that a good rate function that takes a finite
positive value is homogeneous. By the
contraction principle, the result gives large deviations principles for the convex hulls and the componentwise maxima of the sample
clouds. Whether or not $q$ is a good rate function, the most likely way for the sample cloud to leave a neighbourhood of $\sE$ is through one
outlying sample. If $q$ is a good rate function, then the minimizers of $I$ also give the most likely positions of this sample, whereas in
the example of Figure~\ref{fig:deviation} with regularly varying tails all positions outside the neighbourhood have the same rate, and the conditional
distribution of the outlying sample converges to a nondegenerate limit.

\section*{Declaration of Generative AI and AI-Assisted Technologies in the Manuscript Preparation Process}
During the preparation of this work the author used Claude (Anthropic, models Opus~5.5 and Fable~5.2) for proof checking, to search the literature, and to write the code for the figure. The author has reviewed and edited the content as needed and takes full responsibility for the content of the published article.

\bibliographystyle{elsarticle-harv}
\bibliography{cloud_letter}
\end{document}